\documentclass[a4paper,11pt]{article}
\usepackage[T1]{fontenc}
\usepackage[margin=1.25in]{geometry}
\usepackage{amsfonts,amsmath,amsthm,amssymb,amscd,mathrsfs}
\usepackage{enumitem}
\usepackage{fancyhdr}
\usepackage{lmodern}
\usepackage[colorlinks=true,linkcolor=black,citecolor=black,urlcolor=black]{hyperref}

\newtheorem{theo}{Theorem}[section]
\newtheorem{prop}[theo]{Proposition}
\newtheorem{lem}[theo]{Lemma}
\newtheorem{rem}[theo]{Remark}
\newtheorem{col}[theo]{Corollary}
\newtheorem{defi}[theo]{Definition}
\newtheorem{ques}[theo]{Question}

\newcommand{\R}{\mathbb{R}}
\newcommand{\C}{\mathbb{C}}

\newcommand{\om}{\tilde{\omega}}
\newcommand{\LL}[1]{\mathcal{L}_{#1}}
\newcommand{\HH}[1]{H^{#1}_{(2),\mathrm{unr}}(X)}
\newcommand{\HHred}[1]{H^{#1}_{(2)}(X)}
\newcommand{\opp}{\mathcal{L}_{\mathrm{opp}}}
\newcommand{\sme}{\mathcal{L}_{\mathrm{same}}}
\newcommand{\eps}{\varepsilon}
\newcommand{\iot}{\iota}
\newcommand{\Dop}{D}
\newcommand{\Dim}{\dim_{\Gamma,t}}

\numberwithin{equation}{section}

\hypersetup{pdftitle={Unreduced $L^2$ Lefschetz Properties and the Euler Characteristic of Symplectically Hyperbolic Manifolds}}

\title{Unreduced $L^2$ Lefschetz Properties and the Euler Characteristic\\
of Symplectically Hyperbolic Manifolds}

\author{{\large Qiang Tan\,\, and\,\, Zuyi Zhang\thanks{E-mail: zhangzuyi1993@pku.edu.cn}}\\
}

\date{}

\begin{document}
\maketitle

\noindent{\bf Abstract:}
We study unreduced $L^2$ Lefschetz properties and the sign of the Euler
characteristic of closed symplectically hyperbolic manifolds of dimension $2n$. We establish an equivalence between unreduced $L^2$ Lefschetz isomorphisms and unreduced $L^2$ exactness in degree $k$ with $n-k\equiv1\pmod2$. Then we prove a spectral gap for the Hodge de Rham operator. Combining this equivalence with Gromov's twisted index argument, we obtain strict signed Euler positivity without imposing integrability or a smallness condition on the Nijenhuis tensor. We also show that these conditions are independent of the compatible almost complex structure, and we construct non-K\"ahler symplectically hyperbolic examples satisfying them, including examples that fail the ordinary hard Lefschetz condition.

\vskip 6pt

\noindent{\bf AMS Classification (2020):} 53D05; 58J22; 57R19.

\vskip 6pt

\noindent{\bf Keywords:} symplectic hyperbolicity, unreduced $L^2$ cohomology,
hard Lefschetz, spectral gap, Novikov--Shubin invariant, projective $L^2$
index, Euler characteristic, surface bundles.

\section{Introduction}\label{sec:intro}

For a closed oriented manifold $M^{2n}$, the Euler characteristic is the
alternating sum of all Betti numbers. In special cases, its sign is controlled by middle-degree topology. There is a long history of studying conditions guaranteeing $(-1)^n\chi(M)>0$. Its answers are from both purely symplectic and analytic approaches.

Gromov \cite{Gromov} introduced K\"ahler hyperbolicity. It means that the
universal cover carries a bounded primitive of the lifted K\"ahler form. In
the K\"ahler case the Hodge Laplacian commutes with the Lefschetz operator,
$[\Delta_d,L]=0$. This commutation, together with the bounded primitive,
concentrates $L^2$ harmonic forms in the middle degree. Gromov's twisted
$L^2$ index argument then gives strict signed Euler positivity for closed
K\"ahler hyperbolic manifolds.

Symplectic hyperbolicity generalizes the bounded primitive condition to the
nonintegrable symplectic setting. There the K\"ahler commutation identities
may not hold. The old proof cannot be carried over directly. It is natural to
look for other analytic or cohomological hypotheses that recover the needed
spectral estimate. Related background on growth, distortion and symplectic
geometry appears in \cite{Polterovich}.

The twisted nonvanishing technique used below is Gromov's general zero-spectrum
argument (\cite{Gromov}). The new input of this paper is the unreduced $L^2$ Lefschetz condition in the $k$th degree such that $n-k\equiv1\pmod2$. It guarantees the closed ranges and the spectral gap that the index argument requires.

\subsection{Relation to earlier work}

Tan, Wang and Zhou \cite{TWZ} proved $(-1)^n\chi(M)\ge0$ for closed
symplectically parabolic manifolds satisfying hard Lefschetz. Their Question
1.7 in \cite{TWZ} asks whether the hard Lefschetz hypothesis can be removed.
The theorem here deals with a related but different question. It uses
symplectic hyperbolicity and an unreduced $L^2$ Lefschetz condition to get the
strict inequality $(-1)^n\chi(M)>0$. It does not solve Question 1.7 in its
unrestricted form.

Huang and Tan \cite{HuangTan} introduce an $L^2$ hard Lefschetz condition on
complete symplectic manifolds. They relate it to symplectically harmonic
representatives. Their theorem identifies such representatives with surjectivity
of the Lefschetz maps on reduced $L^2$-cohomology. %The present paper works with unreduced $L^2$-cohomology. It uses Lefschetz isomorphisms only in parity opposite to $n$, closed operator ranges, and a quantitative spectral gap. The unreduced setting is not a minor notational change. It supplies the closed ranges that the spectral estimate needs.

Huang \cite{Huang24} obtains strict Euler positivity under a smallness
condition on the Nijenhuis tensor. His gap comes from geometric estimates.
The present theorem imposes no small Nijenhuis condition. Its gap comes from
closed range theory. Huang, Tan, and Zhang \cite{HTZ} develop almost
K\"ahler $L^2$-Hodge theory under quantitative nonintegrability conditions.

\subsection{Main results}

\begin{theo}\label{thm:A}
Let $(M^{2n},\omega)$ be a closed connected symplectic manifold with $n\ge1$.
Let $J$ be an $\omega$-compatible almost complex structure and
$g(u,v)=\omega(u,Jv)$. Let $\pi\colon X\to M$ be the universal cover,
$\om=\pi^*\omega$. Assume:
\begin{enumerate}[label=\textup{(H\arabic*)},leftmargin=3.2em,itemsep=1pt]
\item $\om=d\theta$ for a smooth one-form $\theta$ on $X$ with
$B:=\|\theta\|_{L^\infty(X)}<\infty$;
\item for every $k<n$ with $n-k\equiv1\pmod2$, the unreduced $L^2$ Lefschetz map
\begin{equation}\label{eq:U}
\mathbf{L}^{n-k}\colon \HH{k}\longrightarrow \HH{2n-k},\qquad
[\alpha]\longmapsto[\om^{\,n-k}\wedge\alpha],
\end{equation}
is an isomorphism.
\end{enumerate}
Then $(-1)^n\chi(M)>0$.
\end{theo}

The hypothesis appears only in the degrees $k\equiv n+1\pmod2$. Nothing is assumed in the degrees $k\equiv n\pmod 2$. Hypothesis (H2) is
a covering-space analytic condition on unreduced $L^2$ groups. It is not the
ordinary hard Lefschetz condition on the compact manifold $M$. The two
conditions act on different cohomological spaces. No implication between them
is asserted here.

The conditions in Theorem \ref{thm:A} admit several equivalent analytic
forms. The equivalence is stated in Proposition \ref{prop:equiv}.
In short, under symplectic hyperbolicity, the Lefschetz isomorphism condition
can be equivalently described using: 1) triviality of unreduced cohomologies in certain degrees, 2) triviality of reduced cohomologies in certain degrees as well as the closed range requirement of the boundary map, 3) the spectral gap of $d+d^*$.

These conditions are independent of the choice of compatible almost complex
structure (see Proposition \ref{prop:metric}). In Section \ref{sec:examples} we
give a genuinely non-K\"ahler four-manifold satisfying (H1) and (H2). In
Section \ref{sec:general} we state a cohomologically symplectic version of the result.

Let $M$ be a closed connected oriented smooth manifold, $\chi(M)$ be its Euler
characteristic, and $b_k$ be its Betti numbers. All forms are complex valued unless stated otherwise. The $L^2$ norm uses the metric $g$ and the volume density on $X$ lifted from $M$. We write $d_k$ for $d$ acting on $k$-forms, $d_k^*$ for its formal adjoint, and $D=d+d^*$ for the Hodge de Rham operator. The grading $\eps$ is multiplication by $(-1)^k$ on $k$-forms. On a complete manifold $D$ is self-adjoint, with domain $\operatorname{Dom}(D)=\operatorname{Dom}(d)\cap\operatorname{Dom}(d^*)$.

\section{Unreduced $L^2$ cohomology}\label{sec:setting}

Let $(M^{2n},\omega)$ be closed connected symplectic, $J$ compatible, $g(u,v)=\omega(u,Jv)$. Let $\pi\colon X\to M$ be the universal cover with deck transformation $\Gamma=\pi_1(M)$. Since $M$ is compact, $g$ is complete, so $X$ is complete. Put $\om=\pi^*\omega$. Then $\om$ is closed and nondegenerate. Moreover, $\om$ and all its derivatives are $L^\infty$-bounded, because it is pulled back from a compact manifold. The form $\om^n/n!$ is the volume density of $X$. The weak derivative and the $L^2$ Hodge theory on the cover follow the standard Hilbert complex framework \cite{Dodziuk,BruningLesch,Luck}. Because the manifold is complete, integration by parts is valid and the core property holds \cite{Gaffney}.

\begin{defi}\label{def:hyp}
$(M,\omega)$ is \emph{symplectically hyperbolic} if there is a smooth
one-form $\theta$ on $X$ with
\begin{equation}\label{eq:hyp}
\om=d\theta,\qquad B:=\|\theta\|_{L^\infty(X)}<\infty .
\end{equation}
\end{defi}

For each $k$, let $\LL{k}=L^2\Omega^k(X;\C)$ be the Hilbert space of $L^2$
$k$-forms. Let
\begin{equation}\label{eq:dom}
d_k\colon \operatorname{Dom}(d_k)\subset\LL{k}\longrightarrow \LL{k+1},\qquad
\operatorname{Dom}(d_k)=\{\alpha\in\LL{k}:\ d\alpha\in\LL{k+1}\ \text{distributionally}\}
\end{equation}
be the weak exterior derivative. The operator $d_k$ is closed and densely
defined. Since $X$ is complete, it coincides with the minimal closed extension
of $d$ from smooth compactly supported forms \cite{Gaffney}. Set
\begin{equation}\label{eq:unred}
\HH{k}=\ker d_k\big/\operatorname{im}d_{k-1},
\qquad
\HHred{k}=\ker d_k\big/\overline{\operatorname{im}d_{k-1}} .
\end{equation}
The first is the \emph{unreduced} $L^2$ cohomology, the second the reduced
one. The quotient map $\HH{k}\to\HHred{k}$ is surjective. Neither group is a
priori finite dimensional.

The unreduced quotient remembers whether a closed form has a true $L^2$ primitive. Here the primitive of a form $\alpha$ means a form $\beta$ such that $d\beta=\alpha$. The reduced quotient only records whether it is a limit of primitives. This distinction matters when a range is not closed (see \cite{Farber}).

\begin{prop}\label{prop:metric}
The unreduced $L^2$ cohomology groups, the kernels and ranges of the
differentials $d_k$, and condition $($H2$)$ are independent of the choice of
$\omega$-compatible almost complex structure $J$. The same holds for any two
Riemannian metrics on $M$.
\end{prop}

\begin{proof}
Let $g_0,g_1$ be two metrics lifted to $X$. Since $M$ is compact, there is
$C\ge1$ with $C^{-1}g_0\le g_1\le Cg_0$. The same inequalities hold on the
cover. In each degree the $L^2$ spaces coincide as vector spaces, with
equivalent Hilbert norms.

The distributional exterior derivative does not depend on the metric. Hence
the domains, the kernels and the images of $d_k$ coincide for the two metrics.
The unreduced and reduced cohomology groups therefore coincide. The Lefschetz
operator depends only on $\om$, not on $J$. Its action on these groups is
identical. Thus (H2) holds for one metric exactly when it holds for the other.
\end{proof}

\begin{lem}\label{lem:wellf}
For every $q\ge1$, exterior multiplication by $\om^{q}$ is bounded on
$\LL{k}$. More precisely,
\begin{equation}\label{eq:multbound}
\|\om^{q}\wedge\alpha\|_{L^2}\le C_{n,k,q}\,\|\om\|_\infty^{q}\,\|\alpha\|_{L^2},
\end{equation}
where $C_{n,k,q}$ depends only on $n$, $k$ and $q$. It maps $\ker d_k$ into
$\ker d_{k+2q}$ and $\operatorname{im}d_{k-1}$ into
$\operatorname{im}d_{k+2q-1}$. Hence it induces a map
$\mathbf{L}^{q}\colon\HH{k}\to\HH{k+2q}$.
\end{lem}

\begin{proof}
The pointwise exterior multiplication by the bounded form $\om^q$ has finite
operator norm. This gives the $L^2$ estimate \eqref{eq:multbound}. If
$d\alpha=0$, then
$$d(\om^q\wedge\alpha)=q\,\om^{q-1}\wedge d\om\wedge\alpha+\om^q\wedge
d\alpha=0,$$ because $d\om=0$. If $\alpha=d\beta$ with
$\beta\in\operatorname{Dom}(d_{k-1})$, then
$d(\om^q\wedge\beta)=\om^q\wedge d\beta$. Thus $\om^q\wedge\alpha$ is an
$L^2$ boundary of the $L^2$ form $\om^q\wedge\beta$. The weak Leibniz rule
applies to products of a bounded closed form with a form in the weak domain of
$d$.
\end{proof}

For $k<n$ with $n-k$ odd, \eqref{eq:U} is the map $\mathbf{L}^{n-k}$ of Lemma
\ref{lem:wellf} with $q=n-k\ge1$. We single out this hypothesis.

\begin{defi}\label{def:U}
We say \emph{(U) holds} if, for every $k<n$ with $n-k$ odd,
$\mathbf{L}^{n-k}\colon\HH{k}\to\HH{2n-k}$ is an isomorphism.
\end{defi}

Since $2n-k>n$ for $k<n$, (U) relates a low degree to a high degree $k\equiv n+1\pmod2$, exactly as hard Lefschetz does in the compact case.
The difference is that both sides are analytic objects on the noncompact $X$.
No direct unreduced $L^2$ Poincar\'e duality is used.

The hypothesis $B<\infty$ in $($H1$)$ enters into the argument through the following bounded primitive homotopy. For $q\ge1$ define an operator
\begin{equation}\label{eq:Sq}
S_q(\alpha)=\theta\wedge\om^{\,q-1}\wedge\alpha .
\end{equation}
Because $\theta$ and $\om$ are bounded, $S_q$ is a bounded operator of degree
$2q-1$ between the relevant $L^2$ spaces. %The bounded primitive homotopy itself is classical. It goes back to Gromov's original argument and is not a new result here.

\begin{lem}\label{lem:Lzero}
Assume \eqref{eq:hyp}, then
\begin{equation}\label{eq:homotopy}
\mathbf{L}^{q}=dS_q+S_qd .
\end{equation}
Consequently, for every $q\ge1$ and every $k$, the induced map
$\mathbf{L}^{q}\colon\HH{k}\to\HH{k+2q}$ of Lemma \ref{lem:wellf} is zero.
\end{lem}

\begin{proof}
Let $\alpha\in\operatorname{Dom}(d_k)$. By the distributional Leibniz rule,
and using $d\theta=\om$, $d\om=0$,
\begin{equation}\label{eq:dbeta}
dS_q\alpha
=d(\theta\wedge\om^{q-1}\wedge\alpha)
=\om^{q}\wedge\alpha-\theta\wedge\om^{q-1}\wedge d\alpha
=\om^{q}\wedge\alpha-S_qd\alpha .
\end{equation}
Thus $\om^q\wedge\alpha=dS_q\alpha+S_qd\alpha$. On cohomology this says
$\mathbf{L}^{q}=dS_q+S_qd$, so every positive Lefschetz power is boundedly
chain null-homotopic. Its induced map on both reduced and unreduced
cohomology vanishes.

For the unreduced statement, take $d\alpha=0$. Then
$\om^q\wedge\alpha=dS_q\alpha$, and $S_q\alpha$ is an actual $L^2$ form. Its
class in $\HH{k+2q}$ therefore vanishes.
\end{proof}

Under \eqref{eq:hyp}, Lemma \ref{lem:Lzero} says every positive power of Lefschetz operator acts as zero on the unreduced groups. Hence, in degree $k\equiv n+1\pmod2$, the Lefschetz isomorphism in (U) is equivalent to the vanishing of the unreduced group.

\section{Closed ranges, equivalence, and Euler positivity}\label{sec:gap}

\subsection{Opposite parity vanishing and closed ranges}

\begin{prop}\label{prop:vanish}
Assume \eqref{eq:hyp} and $($U$)$. Then
\begin{equation}\label{eq:vanish}
\HH{k}=0\qquad\text{whenever }n-k\text{ is odd}.
\end{equation}
\end{prop}

\begin{proof}
Let $k<n$ with $n-k$ odd. By (U),
$\mathbf{L}^{n-k}\colon\HH{k}\to\HH{2n-k}$ is an isomorphism. By Lemma
\ref{lem:Lzero} it is zero. An isomorphism that is zero has zero source and
zero target. Hence $\HH{k}=0$ and $\HH{2n-k}=0$.

Now let $k>n$ with $n-k$ odd, and put $j=2n-k$. Then $j<n$ and
$n-j=k-n$ is odd. The preceding paragraph applies to $j$ and gives
$\HH{j}=0$. But $\HH{j}$ is the target of the isomorphism
$\mathbf{L}^{n-j}$, so $\HH{2n-j}=\HH{k}=0$ as well.
\end{proof}

Since $\HH{k}=0$ means $\ker d_k=\operatorname{im}d_{k-1}$ with no closure
taken, and $\ker d_k$ is closed because $d_k$ is closed, we obtain:

\begin{col}\label{col:closed}
Under \eqref{eq:hyp} and $($U$)$, for every $k$ with $n-k$ odd the subspace
$\operatorname{im}d_{k-1}\subset\LL{k}$ is closed, and equals $\ker d_k$.
\end{col}

\begin{proof}
$\ker d_k$ is the kernel of a closed operator, hence closed. By
\eqref{eq:vanish} it equals $\operatorname{im}d_{k-1}$.
\end{proof}

\begin{rem}\label{rem:reduced}
In particular $\HHred{k}=0$ in these degrees. The converse fails. Vanishing
of the reduced group only gives
$\ker d_k=\overline{\operatorname{im}d_{k-1}}$. The closure is essential
when the range is not closed. Corollary \ref{col:closed} supplies the missing
closedness. This, not the mere vanishing, produces the quantitative gap below.
\end{rem}

\begin{lem}\label{lem:cre}
Let $T\colon\operatorname{Dom}(T)\subset H_0\to H_1$ be a densely defined
closed operator between Hilbert spaces with closed range. Then there is $C>0$
with
\begin{equation}\label{eq:cre}
\|u\|_{H_0}\le C\,\|Tu\|_{H_1}\qquad
\text{for all }u\in\operatorname{Dom}(T)\cap(\ker T)^\perp .
\end{equation}
\end{lem}

\begin{proof}
Let $V=\operatorname{Dom}(T)\cap(\ker T)^\perp$, and let
$T_0\colon V\to\operatorname{im}T$ be the restriction.
Notice that
$T_0u=0$ means $u\in\ker T$, and $u\perp\ker T$ then gives $u=0$. $T_0$ is injective.
It is also surjective. Actually, given $v=Tu$ with $u\in\operatorname{Dom}(T)$, decompose
$u=u_{\ker}+u_\perp$ orthogonally. Then $u_\perp\in\operatorname{Dom}(T)$,
$u_\perp\perp\ker T$, and $Tu_\perp=Tu=v$.

Let $S=T_0^{-1}\colon\operatorname{im}T\to(\ker T)^\perp$. We claim $S$ is
closed. If $v_j\to v$ in $\operatorname{im}T$ and $Sv_j\to u$ in $H_0$, then
$Sv_j\in\operatorname{Dom}(T)$ and $T(Sv_j)=v_j\to v$. Closedness of $T$
gives $u\in\operatorname{Dom}(T)$ and $Tu=v$. Moreover $Sv_j\perp\ker T$ for
all $j$, so the limit $u$ is also orthogonal to $\ker T$, hence $u=Sv$.
Finally $\operatorname{im}T$ is a closed subspace of $H_1$, hence a Banach
space. The closed graph theorem applied to $S$ gives boundedness. With $v=Tu$
this is \eqref{eq:cre}.
\end{proof}

We use the standard closed-range duality. For a densely defined closed
operator $T$, the range of $T$ is closed if and only if the range of $T^*$ is
closed. Indeed $(\operatorname{im}T)^\perp=\ker T^*$ and
$(\operatorname{im}T^*)^\perp=\ker T$. Lemma \ref{lem:cre} applied to $T$ and to $T^*$ converts closedness into coercivity and back (see
\cite{BruningLesch}).

\begin{prop}\label{prop:dclosed}
Assume \eqref{eq:hyp} and $($U$)$. Then for every $k$ with $n-k$ odd, both $\operatorname{im}d_{k-1}$ and $\operatorname{im}d_k$ are closed in
$\LL{k}$ and $\LL{k+1}$ respectively.
\end{prop}

\begin{proof}
The first assertion is Corollary \ref{col:closed}. For the second, apply
Corollary \ref{col:closed} to the degree $2n-k$. Then $(2n-k)-n=n-k$ is odd. This gives that
$\operatorname{im}d_{2n-k-1}$ is closed. By the duality recalled above, so is
$\operatorname{im}d^*_{2n-k-1}$. The Hodge star gives the unitary
equivalence (up to sign)
\begin{equation}\label{eq:star}
d_k=\pm\,{*}\,d^*_{2n-k-1}\,{*} ,
\end{equation}
because ${*}$ maps $\LL{k+1}$ to $\LL{2n-k-1}$ unitarily and intertwines $d$
with $\pm d^*$. A unitary conjugate of an operator with closed range has
closed range, so $\operatorname{im}d_k$ is closed. At the endpoints $d_{-1}$
and $d_{2n}$ are the zero maps, whose images are closed.
\end{proof}

For every differential $d_j\colon\LL{j}\to\LL{j+1}$, either $n-j\equiv1\pmod2$ or $n-j-1\equiv1\pmod2$. Hence Proposition \ref{prop:dclosed} gives:

\begin{col}\label{col:allclosed}
Under \eqref{eq:hyp} and $($U$)$, $\operatorname{im}d_j$ is closed for every $j$.
The natural map $\HH{j}\to\HHred{j}$ is therefore an isomorphism in every
degree. In each degree, the strong Hodge decomposition holds:
\begin{equation}\label{eq:hodge}
L^2\Omega^k(X)=\HHred{k}\oplus\operatorname{im}d_{k-1}\oplus\operatorname{im}d_k^* .
\end{equation}
\end{col}

\subsection{The spectral gap for $d+d^*$}

The operator $\Dop=d+d^*$ is self-adjoint on the complete manifold $X$, with $\Dop^2=dd^*+d^*d$ on $\operatorname{Dom}(\Dop^2)$. Write
\begin{equation}\label{eq:parity}
\opp=\bigoplus_{n-k\ \mathrm{odd}}\LL{k},\qquad
\sme=\bigoplus_{n-k\ \mathrm{even}}\LL{k},
\end{equation}
the orthogonal decomposition of $\LL{}=\bigoplus_k\LL{k}$ into the subspaces
of parity opposite to, respectively the same as, the middle degree. The
operators $d$ and $d^*$ exchange the two subspaces.

\begin{theo}\label{thm:gap}
Assume \eqref{eq:hyp} and $($U$)$. Then there is $\lambda>0$ such that
\begin{equation}\label{eq:gap}
\|\Dop u\|_{L^2}\ \ge\ \lambda\,\|u\|_{L^2}
\qquad\text{for all }u\in\operatorname{Dom}(\Dop)\cap\opp .
\end{equation}
Equivalently, for $u\in\operatorname{Dom}(\Dop^2)\cap\mathcal L_{\mathrm{opp}}$,
$\langle \Dop^2u,u\rangle\ge\lambda^2\|u\|^2$. For general
$u\in\operatorname{Dom}(\Dop)$ the inequality is \eqref{eq:gap} itself, read
in the quadratic form sense.
\end{theo}

\begin{proof}
Fix $k$ with $n-k$ odd, and let
$u\in\operatorname{Dom}(d_k)\cap\operatorname{Dom}(d^*_{k-1})$. Decompose
orthogonally
\begin{equation}\label{eq:split}
u=u_0+u_1,\qquad u_0\in Z_k:=\ker d_k,\quad u_1\in(Z_k)^\perp .
\end{equation}
By Corollary \ref{col:closed}, $Z_k=\operatorname{im}d_{k-1}$, so
$u_1\perp\operatorname{im}d_{k-1}$. Since
$(\ker d^*_{k-1})^\perp=\overline{\operatorname{im}d_{k-1}}=\operatorname{im}d_{k-1}$
by Proposition \ref{prop:dclosed}, we get $d^*_{k-1}u_1=0$. Also
$d_ku_0=0$. Hence
\begin{equation}\label{eq:du}
d u=d u_1,\qquad d^*u=d^*u_0 .
\end{equation}

Since $u_1\in\operatorname{Dom}(d_k)\cap(\ker d_k)^\perp$ and the range of $d_k$
is closed by Proposition \ref{prop:dclosed}, Lemma \ref{lem:cre} gives
$C_k>0$ with $\|u_1\|\le C_k\|du\|$. Similarly
$u_0\in\operatorname{Dom}(d^*_{k-1})\cap(\ker d^*_{k-1})^\perp$, and the
range of $d^*_{k-1}$ is closed, so there is $C'_k>0$ with
$\|u_0\|\le C'_k\|d^*u\|$. With $A_k=\max\{C_k,C'_k\}$ and
$u_0\perp u_1$,
\begin{equation}\label{eq:energy}
\|u\|^2=\|u_0\|^2+\|u_1\|^2\le A_k^2\big(\|du\|^2+\|d^*u\|^2\big).
\end{equation}

For smooth compactly supported forms,
$\|\Dop u\|^2=\|du\|^2+\|d^*u\|^2$, because
$\Dop^2=dd^*+d^*d$ and the cross terms integrate to zero. Since $X$ is
complete, smooth compactly supported forms are a core for $\Dop$. By density
and closedness the identity extends to $\operatorname{Dom}(\Dop)$. Combining
with \eqref{eq:energy} gives
\begin{equation}\label{eq:gapdeg}
\|\Dop u\|\ \ge\ A_k^{-1}\|u\| \qquad
(u\in\operatorname{Dom}(\Dop)\cap\LL{k}).
\end{equation}

There are finitely many degrees $k$ with $0\le k\le 2n$ and $n-k$ odd. Set
\begin{equation}\label{eq:lambda}
\lambda=\min_{0\le k\le 2n,\ n-k\ \mathrm{odd}} A_k^{-1}>0 .
\end{equation}
For $u\in\operatorname{Dom}(D)\cap\opp$, write $u=\sum_k u_k$ according to the degrees. Therefore,
\begin{equation}\label{eq:splitenergy}
\|du\|^2=\sum_k\|du_k\|^2,\qquad
\|d^*u\|^2=\sum_k\|d^*u_k\|^2.
\end{equation}
Summing \eqref{eq:gapdeg} over these degrees gives
$\|\Dop u\|^2\ge\lambda^2\|u\|^2$, which is \eqref{eq:gap}.
\end{proof}

\begin{rem}\label{rem:gapuse}
$(i)$ The gap is strictly stronger than the vanishing of harmonic $L^2$ forms
of degree $k\equiv n+1\pmod2$. It excludes sequences such that $u_j\in\opp$ with $\|u_j\|=1$ and $\|\Dop u_j\|\to0$. The distinction between $\ker\Delta_d=\{0\}$ and $0\notin\operatorname{spec}(\Delta_d)$ is discussed in \cite{Lott}.

$(ii)$ The proof uses the closed range of both $d_k$ and $d^*_{k-1}$ in the
given degree. It does not use any assumption in the degrees $k\equiv n\pmod2$, in
accordance with the hypothesis of Theorem \ref{thm:A}.
\end{rem}

The gap on $\opp$ upgrades to a gap away from the kernel on the whole space.

\begin{lem}\label{lem:block}
Let $H=H_0\oplus H_1$ be an orthogonal decomposition of a Hilbert space, and
let $D$ be self-adjoint and exchange $H_0$ and $H_1$. Write
\begin{equation}\label{eq:block}
D=\begin{pmatrix}0&A^*\\ A&0\end{pmatrix},
\end{equation}
where $A\colon\operatorname{Dom}(A)\subset H_0\to H_1$ is densely defined and
closed. Assume $\|Au\|\ge\lambda\|u\|$ for $u\in\operatorname{Dom}(A)$. Then
$\ker A=\{0\}$, $\operatorname{im}A$ is closed, and
\begin{equation}\label{eq:adjgap}
\|A^*v\|\ge\lambda\|v\|
\end{equation}
for every $v\in\operatorname{Dom}(A^*)\cap(\ker A^*)^\perp$.
\end{lem}

\begin{proof}
Injectivity follows immediately from the estimate. To prove closedness of the
range, suppose $Au_j\to y$. Then
$\lambda\|u_j-u_\ell\|\le\|Au_j-Au_\ell\|$, so $(u_j)$ is Cauchy. Let
$u_j\to u$. Since $A$ is closed, $u\in\operatorname{Dom}(A)$ and $Au=y$.
Thus $\operatorname{im}A$ is closed.

Now take $v\in\operatorname{Dom}(A^*)\cap(\ker A^*)^\perp$. Because the
range is closed, $(\ker A^*)^\perp=\operatorname{im}A$. Hence $v=Au$ for
some $u\in\operatorname{Dom}(A)$, and $\|u\|\le\lambda^{-1}\|v\|$. Moreover
\begin{equation*}
\|v\|^2=\langle Au,v\rangle=\langle u,A^*v\rangle
\le\|u\|\,\|A^*v\|\le\lambda^{-1}\|v\|\,\|A^*v\|.
\end{equation*}
For nonzero $v$, dividing by $\|v\|$ proves \eqref{eq:adjgap}. The zero case
is automatic.
\end{proof}

Apply Lemma \ref{lem:block} with $H_0=\opp$, $H_1=\sme$. Theorem
\ref{thm:gap} supplies the estimate on $A=D|_{\opp}$. We obtain:

\begin{col}\label{col:fullgap}
Under \eqref{eq:hyp} and $($U$)$, with $\lambda$ as in Theorem \ref{thm:gap},
\begin{equation}\label{eq:fullgap}
\|\Dop u\|\ge\lambda\|u\|
\qquad\text{for }u\in\operatorname{Dom}(\Dop)\cap(\ker\Dop)^\perp .
\end{equation}
Equivalently
\begin{equation}\label{eq:spec}
\operatorname{spec}(\Dop)\subset(-\infty,-\lambda]\cup\{0\}\cup[\lambda,\infty).
\end{equation}
Zero may be absent; if present, it is an eigenvalue.
\end{col}

\subsection{The equivalence}

\begin{lem}\label{lem:energyclosed}
Let $\cdots\to L_{k-1}\xrightarrow{d_{k-1}}L_k\xrightarrow{d_k}L_{k+1}\to\cdots$
be a Hilbert complex. Suppose that in degree $k$ there is $\lambda>0$ such
\begin{equation}\label{eq:energyclosed}
\|du\|^2+\|d^*u\|^2\ge\lambda^2\|u\|^2
\end{equation}
for every $u\in\operatorname{Dom}(d_k)\cap\operatorname{Dom}(d^*_{k-1})$. Then
\begin{equation}\label{eq:closedidentity}
\ker d_k=\operatorname{im}d_{k-1}.
\end{equation}
\end{lem}

\begin{proof}
First we establish that $\operatorname{im}d_{k-1}$ is closed. Take
$u\in\operatorname{Dom}(d^*_{k-1})\cap(\ker d^*_{k-1})^\perp$. General
Hilbert space duality gives
$(\ker d^*_{k-1})^\perp=\overline{\operatorname{im}d_{k-1}}$. Since
$d_kd_{k-1}=0$ and $\ker d_k$ is closed,
$\operatorname{im}d_{k-1}\subseteq\ker d_k$, and so $du=0$. Applying
\eqref{eq:energyclosed} yields
$\|d^*_{k-1}u\|^2\ge\lambda^2\|u\|^2$, equivalently
$\|u\|\le\lambda^{-1}\|d^*_{k-1}u\|$. This is the closed range estimate on
the orthogonal complement of the adjoint's kernel. Hence
$\operatorname{im}d^*_{k-1}$ is closed, and by the closed range theorem so is
$\operatorname{im}d_{k-1}$.

Next, if $\alpha\in\HHred{k}$, then $d\alpha=d^*\alpha=0$. Equation
\eqref{eq:energyclosed} implies that $0\ge\lambda^2\|\alpha\|^2$, so $\alpha=0$.
The weak Hodge decomposition of closed forms is
$\ker d_k=\HHred{k}\oplus\operatorname{im}d_{k-1}$. The first summand
vanishes and the second one is already closed. Consequently
$\ker d_k=\operatorname{im}d_{k-1}$.
\end{proof}

The conditions introduced so far are combined into the following equivalence.

\begin{prop}\label{prop:equiv}
Assume symplectic hyperbolicity \eqref{eq:hyp}. The following are equivalent.
\begin{enumerate}[label=\textup{(\roman*)},leftmargin=3.2em,itemsep=1pt]
\item Hypothesis $(U)$: the unreduced $L^2$ Lefschetz maps are isomorphisms in
every degree $k<n$ with $n-k$ odd.
\item $\HH{k}=0$ for every $k$ with $n-k$ odd.
\item $\HHred{k}=0$ for every $k$ with $n-k$ odd, and every range
$\operatorname{im}d_j$ is closed.
\item There is $\lambda>0$ such that
$\|\Dop u\|\ge\lambda\|u\|$ for every
$u\in\operatorname{Dom}(\Dop)\cap\opp$.
\end{enumerate}
\end{prop}

\begin{proof}
(i) $\Rightarrow$ (ii) is Proposition \ref{prop:vanish}.
(ii) $\Rightarrow$ (iii): the unreduced group vanishes, so
$\ker d_k=\operatorname{im}d_{k-1}$. Since $\ker d_k$ is closed, the range is
closed. Corollary \ref{col:closed} and Proposition \ref{prop:dclosed} then
give all ranges closed. The reduced group vanishes as a quotient.
(iii) $\Rightarrow$ (iv): the closed ranges give Theorem \ref{thm:gap}.
(iv) $\Rightarrow$ (ii): fix $k$ with $n-k$ odd. The estimate (iv) and the
energy identity $\|\Dop u\|^2=\|du\|^2+\|d^*u\|^2$ give
\eqref{eq:energyclosed} in degree $k$. Lemma \ref{lem:energyclosed} then
gives $\ker d_k=\operatorname{im}d_{k-1}$, which is exactly
$\HH{k}=0$. This derives closedness directly from the spectral estimate; no Green operator or closed range conclusion is used.
(ii) $\Rightarrow$ (i): by Lemma \ref{lem:Lzero} the Lefschetz map is zero
with domain and codomain zero it is an isomorphism.
\end{proof}

The closed range condition in (iii) is the spectral gap case encoded by the
Novikov--Shubin invariant $\infty^+$  (see \cite{MathaiShubin,GromovShubin}).
Closed ranges can be studied on cellular chain complexes as well, by the
homotopy invariance results in \cite{LottLuck,GromovShubin}. This points
toward topological criteria for (U), rather than purely analytic ones.

\subsection{Zero in the spectrum and the proof of Theorem \ref{thm:A}}

We use the following zero spectrum consequence of Gromov's twisted index
argument. For details, see Sections 2.4.A--2.4.B of \cite{Gromov}.

\begin{theo}[Gromov]\label{thm:gromov}
Let $M^{2n}$ be a closed oriented Riemannian manifold. Suppose there is a
closed two-form $\omega$ on $M$ with $\int_M\omega^n\ne0$, and its pullback
to the universal cover has a bounded primitive. Then
\begin{equation}\label{eq:zerospec}
0\in\operatorname{spec}(d+d^*) .
\end{equation}
\end{theo}

The proof uses the signature type grading and the twisted index polynomial
reproduced in Appendix \ref{app:index}. Neither integrability nor an almost
complex structure is essential to the conclusion.

\begin{proof}[Proof of Theorem \ref{thm:A}]
By Proposition \ref{prop:vanish}, $\HH{k}=0$ for $k\equiv n+1\pmod2$. Hence $\ker D\cap\opp=\{0\}$. An $L^2$ harmonic form of degree $k\equiv n+1\pmod2$ would represent a vanishing unreduced class, and a
harmonic exact $L^2$ form is zero.

Corollary \ref{col:fullgap} gives a gap away from the harmonic kernel:
\begin{equation}\label{eq:fullgap0}
\operatorname{spec}(\Dop)\subset(-\infty,-\lambda]\cup\{0\}\cup[\lambda,\infty).
\end{equation}

By Theorem \ref{thm:gromov}, $0\in\operatorname{spec}(\Dop)$. Thus zero is an
isolated point of the spectrum. For a self adjoint operator, every isolated
spectral point is an eigenvalue. So $\ker D\ne\{0\}$.

The ordinary $L^2$ Euler formula of Atiyah \cite{Atiyah} gives
\begin{equation}\label{eq:atiyah}
\chi(M)=\sum_{k=0}^{2n}(-1)^k b_k^{(2)}(X)
=(-1)^n\sum_{\substack{0\le k\le 2n\\ k\equiv n\ (\mathrm{mod}\ 2)}}b_k^{(2)}(X),
\end{equation}
where the last equality uses $\ker D\cap\opp=\{0\}$. The harmonic kernel is
nonzero and lies the degree $k\equiv n\pmod2$. Faithfulness of the von Neumann
trace therefore gives
\begin{equation}\label{eq:pos}
\sum_{\substack{0\le k\le 2n\\ k\equiv n\ (\mathrm{mod}\ 2)}}b_k^{(2)}(X)>0 .
\end{equation}
Combining \eqref{eq:atiyah} and \eqref{eq:pos} yields
\begin{equation}\label{eq:final}
(-1)^n\chi(M)>0 .
\end{equation}
\end{proof}

%\begin{rem}\label{rem:eulerform}
%The Euler formula \eqref{eq:atiyah} sums over all same-parity degrees. It does not identify $(-1)^n\chi(M)$ with the middle $L^2$ Betti number $b_n^{(2)}(X)$. Such an equality would require $b_k^{(2)}(X)=0$ for every $k\ne n$, a stronger vanishing theorem that is not established here. Under only reduced vanishing in opposite parity degrees, the formula still reads \eqref{eq:atiyah} with a nonnegative same-parity sum. The strict positivity above uses the nonzero harmonic kernel supplied by Theorem \ref{thm:gromov}, together with the gap that separates zero from the nonzero spectrum.
%\end{rem}

\section{A non-K\"ahler example}\label{sec:examples}

This section constructs a closed symplectically hyperbolic four-manifold that
satisfies (H2) but admits no K\"ahler structure and fails ordinary hard
Lefschetz. The construction follows the standard surface bundle picture.
The cellular comparison and the Mayer--Vietoris conventions used below are documented in \cite{LottLuck,GromovShubin}. %We have not checked whether the present closed-range calculation for surface bundles has already appeared elsewhere.

\subsection{The surface bundle}

Let $F=\Sigma_g$ and $B=\Sigma_h$, with $g,h\ge2$. Let $c\subset F$ be a
nonseparating simple closed curve. Let $T_c\colon F\to F$ be a positive Dehn
twist about $c$. It may be chosen to preserve a fixed area form on $F$ and
to fix a point outside its support.

Write
\begin{equation}\label{eq:pi1B}
\pi_1(B)=\langle a_1,b_1,\dots,a_h,b_h\mid
\prod_{j=1}^h[a_j,b_j]=1\rangle .
\end{equation}
Define a monodromy representation
$\rho\colon\pi_1(B)\to\operatorname{Diff}^+(F)$ by
\begin{equation}\label{eq:rho}
\rho(a_1)=T_c,\qquad
\rho(b_1)=\rho(a_2)=\rho(b_2)=\cdots=\rho(a_h)=\rho(b_h)=\mathrm{Id}.
\end{equation}
Every commutator in the defining relation maps to the identity, so $\rho$ is
well defined. The associated flat surface bundle is
\begin{equation}\label{eq:bundle}
F\rightarrow M\xrightarrow{p} B,
\qquad M=(\widetilde B\times F)/\pi_1(B),
\end{equation}
with the diagonal action determined by $\rho$.

\subsection{Symplectic hyperbolicity and the absence of K\"ahler structure}

K\k{e}dra \cite{Kedra} proves that an oriented surface bundle with fiber genus at
least two over a symplectically hyperbolic base admits a hyperbolic
symplectic form (see Corollary 2.2 and Theorem 3.2 of \cite{Kedra}). Both $F$
and $B$ have genus at least two, so the theorem applies to $M$. Thus there
is a symplectic form $\omega_M$ on $M$ satisfying (H1). The bounded vertical
Euler class used in the construction is discussed in \cite{Morita} and
symplectic structures on surface bundles go back to \cite{Thurston}.

We show that $M$ admits no K\"ahler structures by proving that $b_1(M)$ is odd. Because the monodromy fixes a point of $F$, the bundle admits a section $s:B\hookrightarrow M$. Thus, the composition of the maps
\[
H_*(B)\xrightarrow{s_*} H_*(M)\xrightarrow{p_*} H_*(B)
\]
is the identity. As a result, $p_*:H_*(M)\rightarrow H_*(B)$ is surjective. According to \cite[Corollary 9.14]{DavisKirk}, there is an exact sequence from the Serre spectral sequence for the fiber bundle $M$:
\[
H_2(M)\xrightarrow{p_*} H_2(B)\xrightarrow{\tau} H_0(B;H_1(F))\rightarrow H_1(M)\xrightarrow{p_*} H_1(B)\rightarrow 0.
\]
Therefore, the surjectivity of $p_*$ implies $\tau=0$. Moreover,
\[
0\rightarrow H_0(B;H_1(F))\rightarrow H_1(M)\xrightarrow{p_*} H_1(B)\rightarrow 0
\]
is exact. This exact sequence is split by the map $s_*:H_1(B)\rightarrow H_1(M)$. Consequently,
\[
H_1(M)\cong H_0(B;H_1(F))\oplus H_1(B)\cong \frac{H_1(F)}{\mathrm{Im}(T_{c}^*-I)}\oplus H_1(B),
\]
where the second isomorphism comes from the definition of the local coefficients defined in \eqref{eq:rho}.

To calculate $b_1(M)$, note that the action of the Dehn twist on first homology is the action
$T_{c*}(v)=v+(v\cdot[c])[c]$, up to the intersection sign convention. Since $c$ is nonseparating, $[c]\ne0$. The intersection pairing on $H_1(F;\R)$ is nondegenerate, so the functional $v\mapsto v\cdot[c]$ is nontrivial. Hence $\operatorname{im}(T_{c*}-I)=\R[c]$, of dimension one. Therefore
\[
b_1(M)=2h+2g-1
\]
is an odd number. Every compact K\"ahler manifold has even first Betti number \cite{EckmannGuggenheimer1949a,EckmannGuggenheimer1949b,EckmannGuggenheimer1949c}. Thus $M$ admits no K\"ahler structure.

Ordinary hard Lefschetz also fails. The bilinear pairing
\begin{equation}\label{eq:pairing}
Q_\omega([\alpha],[\beta])=\int_M\alpha\wedge\beta\wedge\omega
\end{equation}
is skew-symmetric on $H^1(M;\R)$. Ordinary hard Lefschetz would make this pairing nondegenerate. But $Q_\omega$ is a skew-symmetric form defined on the odd dimensional space $H^1(M,\mathbb{R})$. The result from linear algebra implies that $Q_\omega$ must be degenerate. Therefore, $M$ is not hard Lefschetz. This argument applies to every symplectic form on $M$. Hence no symplectic form on $M$ satisfies ordinary
hard Lefschetz, not merely the particular form constructed by the bundle theorem.

\subsection{Verification of the unreduced $L^2$ exactness}

Let $\widetilde M$ be the universal cover of $M$. It remains to verify
\begin{equation}\label{eq:ex}
H^1_{(2),\mathrm{unr}}(\widetilde M)=H^3_{(2),\mathrm{unr}}(\widetilde M)=0.
\end{equation}
The bundle construction and symplectic hyperbolicity alone do not give (H2).

Cut the base surface $B$ along a nonseparating curve dual to the generator
$a_1$. The resulting surface $B'$ has genus $h-1$ and two boundary
components. By construction the monodromy is trivial on $\pi_1(B')$. Hence
the restriction of the bundle over $B'$ is the product
\begin{equation*}
V=F\times B'.
\end{equation*}
The original bundle is recovered by identifying its two boundary components using $T_c$. This is the same as gluing $E\times[0,1]$ back to $V$, using the maps $I$ and $T_c$ respectively, where $E$ is defined as
\begin{equation*}
E=F\times S^1.
\end{equation*}
The following Mayer-Vietoris sequence is essential for deriving \eqref{eq:ex}.
\begin{equation}\label{eq:MV}
\begin{aligned}
    H^0(E;\ell^2\Gamma)&\longrightarrow H^1(M;\ell^2\Gamma)\longrightarrow H^1(V;\ell^2\Gamma)\xrightarrow{j_0^*-j_1*}
    H^1(E;\ell^2\Gamma)\\
    &\longrightarrow H^2(M;\ell^2\Gamma)\longrightarrow H^2(V;\ell^2\Gamma),
\end{aligned}
\end{equation}
where $\Gamma=\pi_1(M)$, $\ell^2(\Gamma)$ denote the
regular Hilbert $\Gamma$-module, and \(j_i:E\times\{i\}\to V\) are the two attaching map, with the corresponding local coefficient identifications for $i=0,1$. 
The sequence \eqref{eq:MV} is obtained from the usual Mayer-Vietoris sequence with local coefficients, using the same argument from Hatcher \cite[Example 2.48]{Hatcher}.

\paragraph{The $L^2$ cohomology of $V$.}

Since \(B'\) is a compact surface with nonempty boundary, it has the homotopy type of a finite graph \(G=\bigvee_{j=1}^{2h-1}S^1\). Thus \(V\simeq F\times G\), and its universal cover is homotopy equivalent to \(\mathbb H^2\times T\), where \(T\) is the regular tree of valence \(4h-2\). By bounded cellular homotopy invariance \cite[Section 4.1]{PansuL2Betti}, we may compute the unreduced \(L^2\) cohomology for both components and then apply the K\"unneth formula.

For the hyperbolic plane factor, Pansu's calculation \cite[Section 4.2]{Pansu} gives
\[
H^k_{(2),\mathrm{unr}}(\mathbb H^2)=
\begin{cases}
\mathcal H^1_{(2)}(\mathbb H^2),&k=1,\\
0,&k\neq1,
\end{cases}
\]
and establishes that all differential ranges are closed, where $\mathcal H^1_{(2)}(\mathbb H^2)$ is the space of harmonic $1$-forms on $\mathbb{H}^2$. For the tree component, Gaboriau \cite[Section 4.3]{Gaboriau} shows that the cellular boundary operator is surjective. Consequently, its adjoint has closed range, and
\[
H^k_{(2),\mathrm{unr}}(T)=
\begin{cases}
\mathcal H^1_{(2)}(T),&k=1,\\
0,&k\neq1,
\end{cases}
\]
where $\mathcal H^1_{(2)}(T)$ denotes the space of square integrable harmonic 1-cochains on the regular tree \(T\). In particular, the differentials for both factors have closed ranges.

The K\"unneth formula for Hilbert complexes with closed differential ranges (Br\"uning--Lesch \cite[Corollary 2.15]{BruningLesch}; see also Hunsicker--Mazzeo \cite[Proposition 1]{HunsickerMazzeo}) therefore yields
\[
H^k_{(2),\mathrm{unr}}(\mathbb H^2\times T)\cong\bigoplus_{p+q=k}
H^p_{(2),\mathrm{unr}}(\mathbb H^2)\widehat\otimes H^q_{(2),\mathrm{unr}}(T),
\]
where $\widehat\otimes$ is the completed Hilbert space tensor product. It follows that
\[
H^1_{(2),\mathrm{unr}}(\widetilde V)=0.
\]
Moreover, by Berger \cite[Proposition 3.2(ii)]{Berger}, the differential of the tensor product complex has closed ranges. Hence
\[
H^2_{(2),\mathrm{unr}}(\widetilde V)
\]
is Hausdorff. This completes the vertex space calculation.

\paragraph{The $L^2$ cohomology of $E$.}
We apply the similar method as above. The universal cover of $E=F\times S^1$ is
\[
\widetilde E=\mathbb H^2\times\mathbb R.
\]
By Pansu's calculations \cite[Sections 4.2--4.3]{Pansu},
\[
H^0_{(2),\mathrm{unr}}(\mathbb H^2)
=
H^0_{(2),\mathrm{unr}}(\mathbb R)
=0.
\]
Moreover, the differential ranges of the $L^2$ complex
of $\mathbb H^2$ are closed in every degree.

Since the differential ranges of the \(L^2\) complex of \(\mathbb H^2\) are closed in every degree, the hypotheses of the  K\"unneth  theorem for Hilbert complexes \cite[Proposition 1]{HunsickerMazzeo} are satisfied (this theorem requires closed differential ranges in only one of the two factors). Therefore,
\[
H^0_{(2),\mathrm{unr}}(\widetilde E)\cong H^0_{(2),\mathrm{unr}}(\mathbb R)\otimes H^0_{(2),\mathrm{unr}}(\mathbb H^2)=0,
\]
and
\[
H^1_{(2),\mathrm{unr}}(\widetilde E)\cong H^1_{(2),\mathrm{unr}}(\mathbb R)\otimes H^0_{(2),\mathrm{unr}}(\mathbb H^2)\oplus H^0_{(2),\mathrm{unr}}(\mathbb R)\otimes H^1_{(2),\mathrm{unr}}(\mathbb H^2)=0.
\]

\paragraph{The $L^2$ cohomology of $\widetilde M$.}

Since the inclusions of \(V\) and \(E\) into \(M\) induce injective maps on \(\pi_1\), the above unreduced \(L^2\) vanishing and Hausdorffness conclusions remain valid with coefficients in \(\ell^2(\Gamma)\), by the induction properties of \(L^2\)-Betti numbers and Novikov-Shubin invariants \cite[Theorems 1.35(10), Theorem 2.55(7)]{Luck}. As a result,
\begin{equation*}
\begin{gathered}
H^0(E;\ell^2\Gamma)=0,\qquad H^1(E;\ell^2\Gamma)=0,\\
H^1(V;\ell^2\Gamma)=0, \qquad H^2(V;\ell^2\Gamma)\text{ is Hausdorff}.
\end{gathered}
\end{equation*}
Plug the above results into \eqref{eq:MV}, we obtain
\begin{equation*}
H^1(M;\ell^2\Gamma)=0,
\end{equation*}
and the restriction homomorphism
\[
r:H^2(M;\ell^2\Gamma)
\longrightarrow H^2(V;\ell^2\Gamma)
\]
is continuous and injective. Since \(H^2(V;\ell^2\Gamma)\) is Hausdorff, so is \(H^2(M;\ell^2\Gamma)\).

By the standard identification of the cellular cochain complex with coefficients in the regular Hilbert $\Gamma$-module $\ell^2(\Gamma)$ with the $L^2$ cellular cochain complex of the universal cover, and by the bounded $L^2$ de Rham comparison theorem \cite[Theorem 4.1 and Section 4.1.2]{PansuL2Betti},
\[
H^1_{(2),\mathrm{unr}}(\widetilde M)\cong H^1(M;\ell^2\Gamma)\cong0,
\]
and \(H^2_{(2),\mathrm{unr}}(\widetilde M)\) is Hausdorff. Consequently, \(\operatorname{im}d_1\) is closed.

It remains to show that $H^3_{(2),\mathrm{unr}}(\widetilde M)=0$. Since $\widetilde M$ is a complete oriented four-manifold,
the reduced $L^2$ Poincar\'e duality
(cf. Pansu \cite[Section 1.1.2, 4.1.2]{PansuL2Betti})
gives
\[
H^1_{(2)}(\widetilde M)\cong H^3_{(2)}(\widetilde M).
\]
Thus, by the vanishing of
$H^1_{(2),\mathrm{unr}}(\widetilde M)$, we have
\[
H^3_{(2)}(\widetilde M)=0.
\]
Moreover, the closedness of $\operatorname{im}d_1$,
established above, implies by the closed range theorem
that $\operatorname{im}d_1^*$ is closed
(cf. Kato \cite[Theorem 5.13]{Kato}).
Since
\[
d_2=\pm *d_1^**,
\]
the range of $d_2$ is also closed, with the identification of the 3-forms and the 1-forms using the Hodge-$*$ operator. Consequently,
\[
\ker d_3
=
\overline{\operatorname{im}d_2}
=
\operatorname{im}d_2,
\]
and hence
\[
H^3_{(2),\mathrm{unr}}(\widetilde M)=0.
\]

In summary, the constructed manifolds are closed symplectically hyperbolic four-manifolds They do not admit a K\"{a}hler structure. Their first Betti number is $2g+2h-1$, which is odd. They do not satisfy ordinary hard Lefschetz. However, they do satisfy the unreduced $L^2$ hypothesis (H2). Finally, they have signed Euler positivity, namely
\begin{equation*}
\chi(M)=\chi(F)\chi(B)=(2-2g)(2-2h)=4(g-1)(h-1)>0.
\end{equation*}

\section{Generalizations and remaining questions}\label{sec:general}

\subsection{A cohomologically symplectic version}

The pointwise nondegeneracy of $\omega$ is not otherwise used in the bounded homotopy, the closed range argument, or the index argument. The symplectic form is used principally to guarantee $\int_M\omega^n\ne0$. This suggests the following broader statement.

\begin{theo}\label{thm:csymp}
Let $M^{2n}$ be a closed connected oriented smooth manifold. Suppose that there is
a class $a\in H^2(M;\R)$ with $\langle a^n,[M]\rangle\ne0$. Let $\omega$ be
a smooth closed representative of $a$ whose pullback to the universal cover
admits a bounded primitive: $\pi^*\omega=d\theta$,
$\|\theta\|_{L^\infty}<\infty$. Suppose also that
$H^k_{(2),\mathrm{unr}}(X)=0$ whenever $n-k$ is odd. Then
$(-1)^n\chi(M)>0$.
\end{theo}

\begin{proof}
Choose any Riemannian metric on $M$. Unreduced exactness in the degrees $k\equiv n+1\pmod2$ gives closed ranges exactly as in Proposition
\ref{prop:vanish}--\ref{prop:dclosed}. Corollary \ref{col:fullgap} then
gives a gap away from the harmonic kernel. Since
$\int_M\omega^n=\langle a^n,[M]\rangle\ne0$, Theorem \ref{thm:gromov}
applies and gives $0\in\operatorname{spec}(D)$. Thus zero is an isolated
eigenvalue, and $\ker D\ne0$. The exactness of degrees $k\equiv n+1\pmod2$ ensures the harmonic
forms having the same parity as $n$. The Atiyah $L^2$ formula now gives $(-1)^n\chi(M)=\dim_\Gamma\ker D>0$.
\end{proof}

\subsection{Relation to ordinary hard Lefschetz}

Ordinary hard Lefschetz is a condition on the finite dimensional spaces $H^k_{\mathrm{dR}}(M)$. The unreduced $L^2$ condition is a condition on $\ker d_k/\operatorname{im}d_{k-1}$ over the universal cover. These are fundamentally different objects. In particular, the ordinary hard Lefschetz does not directly control whether the image of \(d_k\) on the universal cover \(X\) is closed or not; equivalently, it gives no information about the possible nonempty difference
\[
\overline{\operatorname{im} d_k}\setminus \operatorname{im} d_k,
\]
which measures the failure of closed range. It also does not rule out approximate zero modes of the Hodge--de Rham operator \(D=d+d^*\) on the cover.

Even ordinary hard Lefschetz together with symplectic parabolicity cannot
imply a strict signed Euler inequality without further assumptions. The
standard symplectic torus satisfies ordinary hard Lefschetz and is
symplectically parabolic, while $\chi(T^{2n})=0$. The torus is not
symplectically hyperbolic, so this does not disprove the question below. It
only shows the importance of the bounded-primitive assumption. The example
in Section \ref{sec:examples} shows the converse: ordinary hard Lefschetz is
not necessary for (H2).

\begin{ques}\label{q:gap}
Let $(M^{2n},\omega)$ be closed, connected, symplectically hyperbolic, with
ordinary hard Lefschetz
$\mathbf{L}^{n-k}\colon H^k_{\mathrm{dR}}(M)\cong H^{2n-k}_{\mathrm{dR}}(M)$.
Does the Hodge--de Rham operator of the universal cover satisfy
$\|\Dop u\|_{L^2}\ge\lambda\|u\|_{L^2}$ on degrees $k\equiv n+1\pmod2$, for some $\lambda>0$?
\end{ques}

\appendix

\section{The twisted de Rham operator and its index}\label{app:index}

In this appendix, we describe Gromov's twisted index argument in the symplectic setting of Theorem \ref{thm:A}. 
For its general oriented formulation used in Theorem \ref{thm:csymp}, we refer to \cite{Gromov}.

For real $t$, put on the trivial complex line bundle over $X$ the unitary connection
\begin{equation}\label{eq:conn}
\nabla_t=d-it\,\theta,
\end{equation}
with covariant exterior derivative $d_t=d-it\,\eps(\theta)$ and formal adjoint
$d_t^*=d^*+it\,\iot(\theta)$. Here $\eps(\theta)$ is the wedge product by
$\theta$, and $\iot(\theta)$ is contraction with the metric dual
$\theta^\sharp$. Then
\begin{equation}\label{eq:Dt}
D_t=d_t+d_t^*=D-it\big(\eps(\theta)-\iot(\theta)\big).
\end{equation}

\begin{lem}\label{lem:curv}
$d_t^2=-it\,\om\wedge$, and $C_\theta:=\eps(\theta)-\iot(\theta)$ is
skew-adjoint with $C_\theta^2=-|\theta|^2\operatorname{Id}$ pointwise.
Consequently
\begin{equation}\label{eq:boundDt}
\|D_t-D\|\le |t|\,B .
\end{equation}
\end{lem}

\begin{proof}
$d_t^2=(d-it\eps(\theta))^2=d^2-it\big(d\eps(\theta)+\eps(\theta)d\big)
=-it\,\eps(d\theta)$, because $d\theta=\om$ and $d^2=0$. This is
$-it\,\om\wedge$.

For the second claim, $\eps(\theta)$ and $\iot(\theta)$ are adjoint to each
other, so $C_\theta$ is skew-adjoint. Moreover $\eps(\theta)^2=\iot(\theta)^2=0$,
and the Clifford relation
$\eps(\theta)\iot(\theta)+\iot(\theta)\eps(\theta)=|\theta|^2\operatorname{Id}$
holds. Hence $C_\theta^2=-|\theta|^2\operatorname{Id}$ and
$\|C_\theta v\|\le\|\theta\|_\infty\|v\|$. Therefore
$\|D_tu-Du\|=|t|\,\|C_\theta u\|\le|t|B\|u\|$ for $u$ in the common domain.
Thus $D_t$ is a bounded self adjoint perturbation of the self adjoint
operator $D$, and is self adjoint on the same domain.
\end{proof}

The connection $\nabla_t$ is not invariant under deck transformations, but
its curvature is $\gamma^*\om=\om$ for $\gamma\in\Gamma$.

\begin{lem}\label{lem:gauge}
For each $\gamma\in\Gamma$ the one-form $\gamma^*\theta-\theta$ is closed.
There is $f_\gamma\in C^\infty(X;\R)$ with
\begin{equation}\label{eq:gauge}
\gamma^*\theta-\theta=df_\gamma .
\end{equation}
The function $f_\gamma$ is determined up to an additive constant. We normalize
$f_e=0$ for the identity element $e$.
\end{lem}

\begin{proof}
$d(\gamma^*\theta-\theta)=\gamma^*d\theta-d\theta=\gamma^*\om-\om=0$. Since
$X$ is simply connected, closed implies exact. Two solutions differ by a
closed function, i.e.\ a constant on each connected component. $X$ is
connected, so the difference is a constant. Choosing $f_e=0$ fixes the
normalization.
\end{proof}

\begin{prop}\label{prop:proj}
For $\gamma\in\Gamma$ and $t\in\R$ define
\begin{equation}\label{eq:projop}
U_{\gamma,t}u=e^{-itf_\gamma}\,\gamma^*u .
\end{equation}
Because pullbacks reverse compositions, $U_{\gamma,t}$ gives a projective
right action of $\Gamma$, equivalently a projective representation of the
opposite group $\Gamma^{op}$. To match the standard left-action convention,
set
\begin{equation}\label{eq:V}
V_{\gamma,t}=U_{\gamma^{-1},t}.
\end{equation}
Then $V_{\gamma,t}$ is unitary on $\LL{}$ and commutes with $D_t$. The
operators compose with the standard order:
\begin{equation}\label{eq:cocycle}
V_{\gamma,t}V_{\delta,t}=\sigma_t(\gamma,\delta)\,V_{\gamma\delta,t},
\qquad \sigma_t(\gamma,\delta)\in U(1),
\end{equation}
where $\sigma_t$ satisfies the two-cocycle identity. Hence $\ker D_t$ carries
a projective unitary representation of $\Gamma$.
\end{prop}

\begin{proof}
Unitarity is clear since $\gamma$ is an isometry and $|e^{-itf_\gamma}|=1$.
For the commutation, the Leibniz rule and \eqref{eq:gauge} give
\begin{align*}
d_t(U_{\gamma,t}u)
&=e^{-itf_\gamma}\big(\gamma^*du-it\,\gamma^*\theta\wedge\gamma^*u\big)\\
&=e^{-itf_\gamma}\,\gamma^*\big(du-it\,\theta\wedge u\big)
=e^{-itf_\gamma}\gamma^*(d_tu)
=U_{\gamma,t}(d_tu).
\end{align*}
The same identity holds for the formal adjoint, so $U_{\gamma,t}$ commutes
with $D_t$. The substitution \eqref{eq:V} reverses the composition order, so
\eqref{eq:cocycle} has the standard group order. The multiplier is
normalized because $f_e=0$.
\end{proof}

Thus $\ker D_t$ is not an ordinary $\Gamma$-module but a projective one. The
invariant is the projective von Neumann dimension $\Dim$. It is the trace
obtained by integrating the diagonal of the equivariant projection kernel
over a fundamental domain, with the twist $\sigma_t$. The twisted index
formula below is the projective twisted index theorem for covering spaces.
We refer to \cite{MarcolliMathai} for the rigorous statement. The geometric formulation follows
\cite[Chapter 8]{Ballmann}. The hypotheses are satisfied: the projective
action is unitary, the curvature form $\om$ is $\Gamma$-invariant, and the
twisting connection has locally defined gauge functions.

Choose a local oriented orthonormal coframe $e_1,\dots,e_{2n}$, and let
$c(\xi)=\eps(\xi)-\iot(\xi)$ be Clifford multiplication, so that
$c(\xi)c(\zeta)+c(\zeta)c(\xi)=-2g^{-1}(\xi,\zeta)\operatorname{Id}$.

\begin{lem}\label{lem:tau}
The Clifford volume element
\begin{equation}\label{eq:tau}
\tau=i^{\,n}\,c(e_1)\cdots c(e_{2n})
\end{equation}
is independent of the oriented orthonormal frame. It satisfies $\tau^*=\tau$
and $\tau^2=1$, and anticommutes with $c(\xi)$ for every one-form $\xi$.
Moreover $\tau D_t=-D_t\tau$, so $\ker D_t$ is stable under $\tau$ and splits
into its $\pm1$ eigenspaces. The parity grading $\eps$ commutes with $\tau$,
and preserves each $\tau$-eigenspace.
\end{lem}

\begin{proof}
A change of oriented orthonormal frame acts by an element of $SO(2n)$. The
Clifford volume element transforms by its determinant, which is $1$, so
$\tau$ is well defined. Since $2n$ factors occur, each $c(\xi)$ anticommutes
with $\tau$. Self-adjointness and $\tau^2=1$ follow from the Clifford
relations and the phase in $(\ref{eq:tau})$.

The de Rham operator is a Clifford Dirac operator,
\begin{equation}\label{eq:Dirac}
D=\sum_{j=1}^{2n}c(e_j)\nabla^\Lambda_{e_j},
\end{equation}
where $\nabla^\Lambda$ is induced by the Levi-Civita connection. The Clifford
volume element is parallel, $\nabla^\Lambda\tau=0$. Hence
\begin{equation*}
\tau D=\sum_j\tau c(e_j)\nabla^\Lambda_{e_j}
=-\sum_j c(e_j)\tau\nabla^\Lambda_{e_j}=-D\tau .
\end{equation*}
Also $\tau c(\theta)=-c(\theta)\tau$, and $D_t=D-itc(\theta)$ by
\eqref{eq:Dt}, so $\tau D_t=-D_t\tau$.

Finally, each Clifford multiplication is odd:
$\eps c(e_j)=-c(e_j)\eps$. Since there are $2n$ factors,
\begin{equation*}
\eps\tau=i^n\eps c(e_1)\cdots c(e_{2n})
=(-1)^{2n}i^n c(e_1)\cdots c(e_{2n})\eps=\tau\eps .
\end{equation*}
Thus $\eps$ commutes with $\tau$ and preserves each $\tau$-eigenspace.
\end{proof}

The Clifford volume grading is essential here. The ordinary even odd Euler
grading has index density given by the Euler class $e(TM)$. Twisting it
formally by a line bundle gives $e(TM)\operatorname{ch}(E_t)=e(TM)e^{t\omega/(2\pi)}$.
Since $e(TM)$ already has degree $2n$, the positive degree terms of the
exponential do not contribute to the index. The ordinary Euler graded index
is then constant in $t$, and cannot produce a contradiction when $\chi(M)=0$.
The Clifford volume grading has a nonzero degree zero component in its index
density, which makes the twisting argument work.

Let $\LL{\pm\tau}$ be the $\pm1$ eigenspaces of $\tau$, and put
\begin{equation}\label{eq:P}
P(t)=\Dim\big(\ker D_t\cap\LL{+\tau}\big)
-\Dim\big(\ker D_t\cap\LL{-\tau}\big).
\end{equation}

\begin{prop}\label{prop:P}
The projective twisted index theorem \cite{MarcolliMathai,Ballmann} gives
\begin{equation}\label{eq:PI2}
P(t)=\int_M \mathcal{I}_\tau(TM)\wedge\exp\Big(\frac{t\,\omega}{2\pi}\Big),
\end{equation}
where $\mathcal{I}_\tau(TM)$ is the index density of the
Clifford-volume-graded de Rham symbol. The exterior Clifford module locally
identifies with $S\otimes S^*$, where $S$ is the complex spinor bundle of the
$\mathrm{spin}^c$ structure supplied by $J$; $\tau$ acts on the first factor
and $S^*$ is ungraded. The degree-zero part of the density is
$a_0=\operatorname{rank}S^*=2^n$ in absolute value, and
\begin{equation}\label{eq:lead}
|[t^n]P(t)|=\frac{2^n}{n!\,(2\pi)^n}\int_M\omega^n>0 .
\end{equation}
\end{prop}

\begin{proof}
The index formula \eqref{eq:PI2} is the projective twisted index theorem
applied to the $\tau$-grading; see \cite{MarcolliMathai} and the
Dirac-operator discussion in \cite{Ballmann,BerlineGetzlerVergne,LawsonMichelsohn}.
Under the identification
$\Lambda^\bullet T^*M\otimes\C\cong S\otimes S^*$, the local index density
has the form
\begin{equation}\label{eq:density}
\mathcal{I}_\tau(TM)=\hat A(TM)\,e^{c_1(L)/2}\,\operatorname{ch}(S^*),
\end{equation}
with the $\mathrm{spin}^c$ determinant line $L$ and the chirality convention
chosen so that the leading coefficient has the positive sign in
\eqref{eq:lead}. The degree-zero part of $\operatorname{ch}(S^*)$ is its
rank, $2^n$.

Expanding \eqref{eq:PI2},
\begin{equation}\label{eq:expand}
P(t)=\sum_{j=0}^{n}\frac{t^j}{j!\,(2\pi)^j}\int_M
\mathcal{I}_\tau(TM)\wedge\omega^{\,j},
\end{equation}
since $\omega^j$ has degree $2j$ and terms with $j>n$ vanish in top degree.
The coefficient of $t^n$ receives a contribution only from the degree zero
part $a_0$ of $\mathcal{I}_\tau$, because $\omega^n$ already has the top
degree. This gives \eqref{eq:lead}. Finally $\int_M\omega^n>0$ by the
symplectic orientation. The possible overall sign depends on the
positive chirality convention.
\end{proof}

\begin{col}\label{col:poly}
$P$ is a nonzero polynomial of degree exactly $n$. Hence it has finitely
many real roots, and there are arbitrarily small $t\ne0$ with $P(t)\ne0$.
\end{col}

\begin{proof}
By \eqref{eq:lead} the coefficient of $t^n$ is nonzero, so $P\not\equiv0$ and
its degree is $n$. A nonzero polynomial has finitely many roots.
\end{proof}

\vskip 6pt

\noindent{\bf Data Availability.} No data was used for the research described in the
article.

\vskip 6pt

\noindent{\bf Conflict of interest.} The authors declare that there is no conflict of
interest.

\vskip 6pt

\noindent{\bf Ai disclaimer:}\, Ai was used for explorations and grammar checking.

\vskip 24pt

\noindent Qiang Tan\\
School of Mathematical Sciences,
Jiangsu University, Zhenjiang, Jiangsu 212013, China\\
e-mail: tanqiang@ujs.edu.cn

\vskip 6pt

\noindent Zuyi Zhang\\
Beijing International Center for Mathematical Research, Peking University, Beijing,
100871, China\\
e-mail: zhangzuyi1993@pku.edu.cn

\end{document}